\documentclass[11pt,a4paper]{article}
\usepackage[margin=24mm,top=22mm,bottom=24mm]{geometry}
\usepackage{cmap}
\usepackage[T1]{fontenc}
\usepackage[utf8]{inputenc}
\usepackage[english]{babel}
\usepackage{amsmath,amssymb,amsthm,mathtools}
\usepackage{graphicx,booktabs,array,xcolor}
\definecolor{reviewgreen}{RGB}{0,110,32}
\usepackage[unicode,colorlinks=true,linkcolor=black,citecolor=black,urlcolor=black]{hyperref}
\hypersetup{pdftitle={Quantitative deficit in the time average of z to the fourth power in the Lorenz system},pdfauthor={I. B. Furtat}}
\addto\captionsenglish{%
}
\newtheorem{theorem}{Theorem}

\newtheorem{proposition}{Proposition}
\newtheorem{corollary}{Corollary}
\theoremstyle{definition}

\numberwithin{equation}{section}
\DeclareMathOperator{\dist}{dist}
\DeclareMathOperator{\Div}{div}
\DeclareMathOperator{\supp}{supp}
\newcommand{\R}{\mathbb{R}}
\newcommand{\A}{\mathcal A}
\newcommand{\M}{\mathcal M}
\newcommand{\av}[1]{\langle #1\rangle}

\newcommand{\qzero}{\Gamma_0}
\newcommand{\qone}{\Gamma_1}
\newcommand{\dd}{\mathrm{d}}

\title{Exact Maximum of Long-Time Average of Fourth Power of Vertical Coordinate in Lorenz System}
\author{I.\,B. Furtat\\
\small Institute for Problems in Mechanical Engineering of the Russian Academy of Sciences, St.\ Petersburg, Russia}
\date{}
\begin{document}
\maketitle

\begin{abstract}
The problem of maximizing long-time averages of powers of the vertical coordinate in the classical Lorenz system over all invariant probability measures is studied. For the fourth power, the unique maximizing measure is the normalized time measure on a symmetric periodic orbit. The deficit from the maximum is bounded below by twice the integral of the truncated squared distance to this orbit. The bound quantifies the concentration of nearly maximizing measures near the orbit.
A smooth positive density is constructed whose weighted divergence provides a pointwise upper bound that is attained on the optimal orbit. The proof combines analytic matching of the value and gradient of an auxiliary function along the orbit with rational interval estimates and sign verification in the Bernstein basis. Global optimality of the continued orbit and uniqueness of its maximizing measure are established on an explicit parameter cube.
For positive real exponents up to and including three, the global maximum is attained at the nonzero equilibria. The averages at these equilibria and on the symmetric orbit coincide at a unique positive exponent, which lies strictly between three and four. For every real exponent of at least eighteen, a competing periodic orbit has a strictly larger average than the orbit that maximizes the fourth-power average, which establishes loss of global optimality for that orbit.

\end{abstract}

\section{Introduction}

Even in a chaotic system, the maximal long-time average of an observable can be attained on a periodic orbit \cite{Morro2020}. For the long-time average of $z^4$ in the classical Lorenz system, numerical work identified such an orbit as a candidate for the maximizer and gave upper bounds close to its average \cite{Goluskin2018,Tobasco2018}. {In \cite{Tobasco2018}, an upper bound of $592827.344$ was reported for an orbit average of approximately $592827.338$. Numerical examples in \cite{ZoldiGreenside1997} showed that optimization for some Lorenz observables may require long periodic orbits.}

The proof adds a total time derivative to $z^4$. The average of this derivative along a bounded trajectory is zero, so the expression can be modified pointwise while preserving its long-time average. We construct the correction so that the resulting expression is bounded above throughout the attractor by the average on the selected orbit, with equality on the orbit. The proof is computer-assisted. The formulas and error bounds are derived analytically, and the remaining sign checks use interval arithmetic.
{The verification uses Taylor polynomials with rigorous remainder bounds and sign bounds in the Bernstein basis
\cite{MakinoBerz2003,Garloff1986}.}

We consider the Lorenz system \cite{Lorenz1963} in the form
\begin{equation}
\dot x=\sigma(y-x),\qquad
\dot y=x(\rho-z)-y,\qquad
\dot z=xy-\beta z .
\label{eq:lorenz}
\end{equation}
Here $x=x(t)$, $y=y(t)$, and $z=z(t)$ are dimensionless state coordinates. In the original convection model \cite{Lorenz1963}, $x$ measures the intensity of convective motion, $y$ represents the temperature difference between ascending and descending flows, and $z$ represents the deviation of the vertical temperature profile from linearity. The parameter $\sigma$ is the Prandtl number, $\rho$ is the ratio of the Rayleigh number to its critical value, and $\beta$ is a dimensionless parameter determined by the geometry of the convection cells \cite{Lorenz1963}. The classical parameter values \cite{Lorenz1963} are
\begin{equation}
\theta_0=(\sigma,\rho,\beta)=(10,28,8/3).
\label{eq:classic_param}
\end{equation}
{The original model of thermal convection is discussed in \cite{Saltzman1962}. The geometric model of the attractor and bifurcations of the Lorenz system are described in
\cite{GuckenheimerWilliams1979,Sparrow1982}.}

Rigorous verification of the existence of the attractor and high-precision computations of periodic orbits for this model are reported in
\cite{Tucker2002,Barrio2015}.
{Symbolic dynamics has enabled the computation of an extensive family of periodic orbits \cite{Viswanath2003}. Rigorous lower bounds on the periods of Lorenz orbits, including orbits with prescribed symmetry, were obtained in \cite{ParkerGoluskin2026}.}
{Properties of the space of ergodic measures of geometric Lorenz attractors were studied in \cite{ShiTianWang2026}.}
We consider the global problem of maximizing the average of a given observable over all trajectories, including equilibria and unstable periodic orbits.

Long-time averages can be bounded by the auxiliary function method \cite{Tobasco2018}. An upper bound on the average of an observable follows from an inequality for the sum of the observable and the derivative of an auxiliary function along trajectories. For polynomial systems, the method yields rigorous bounds through sums of squares
{\cite{Goluskin2018,FantuzziEtAl2016}}.
{Applications of this approach in fluid dynamics are reviewed in
\cite{ChernyshenkoEtAl2014,FantuzziArslanWynn2022}.
Sharp bounds on mean heat transport over part of the parameter range were obtained in an extended convection model \cite{OlsonEtAl2021}. The auxiliary function method has also been applied to bound the maximal Lyapunov exponent of the Lorenz system \cite{OeriGoluskin2023}.}
Duality between maximization over invariant measures and the infimum of upper bounds obtained by auxiliary functions was established in \cite{Tobasco2018}.
{The invariant-measure problem can be formulated as a convex optimization problem \cite{KordaHenrionMezic2021}. For hyperbolic flows, the existence of auxiliary corrections differentiable along the flow was studied in \cite{LopesThieullen2005,SuThieullen2024}. For the chosen observable in the classical Lorenz system, the problem is to construct a smooth function that attains the exact upper bound.}

In \cite{FurtatVolume,FurtatDensity}, a positive weight is used to control the rate of change of phase volume transported by the flow. In the present problem, the difference between the weighted and ordinary divergences is added to the observable. The weight is chosen so that the resulting expression attains its maximum on the prescribed orbit and takes strictly smaller values at nearby points off the orbit. The logarithm of the weight serves as the auxiliary function.

The main results are as follows.

\begin{enumerate}

\item We prove that the global maximum of the long-time average of $z^4$ is exactly the average on the indicated orbit and that the maximizing invariant measure is unique. The localization estimates in terms of residual sublevel sets from \cite{Tobasco2018} are supplemented by an explicit lower bound on the deficit in terms of the integral of the truncated squared distance to the orbit, with coefficient $2$.

\item We construct a smooth positive density that attains the exact upper bound. We derive formulas for the local correction that enforces equality on the orbit and verify the conditions for matching it to the exterior bound.

\item Properties of maximizing measures for typical observables of hyperbolic flows and geometric Lorenz attractors were studied in \cite{Morro2020}.
{Robustness of periodic optimality under small perturbations of the observable was previously studied for hyperbolic systems \cite{YuanHunt1999}.}
{For expanding maps and several classes of symbolic systems, maximizing measures have been shown to be periodic for typical observables \cite{Contreras2016,HuangJenkinsonXuZhang2026}. For the full shift on two symbols, a result on periodic maximizers in the sense of prevalence was obtained in \cite{DingLiZhang2024}.}
For the specific orbit studied here, we establish preservation of global optimality and uniqueness of the maximizing measure on an explicit parameter cube and under small symmetric perturbations of the observable. The exact maximum of the average of $xyz^3$ follows from the result for $z^4$ by averaging a total derivative along trajectories.

\item We obtain the exact maximum of the average of $z^p$ for $0<p\le3$. For every {real $p\ge18$}, the average of {$z^p$} on an explicitly specified competing orbit is strictly larger than on the original orbit. This proves loss of global optimality of the original orbit for all these exponents. {On $[17,18]$, we prove that the averages on the two orbits cross at a unique exponent and enclose it in a rigorous interval.}

\end{enumerate}

Section~\ref{sec:problem} formulates the problem and constructs an absorbing region. Section~\ref{sec:maximum} establishes the exact maximum of the average of $z^4$ and uniqueness of the maximizing measure. Section~\ref{sec:robustness} examines robustness under perturbations. Section~\ref{sec:powers} compares the orbits as the exponent increases. Section~\ref{sec:criterion} derives a general sufficient condition for periodic-orbit optimality. Section~\ref{sec:consequences} gives conditional bounds for switching and rare events. Section~\ref{sec:conclusion} summarizes the conclusions, and Section~\ref{sec:reproducibility} describes how to reproduce the computations.

\section{Problem formulation and absorbing region}
\label{sec:problem}

The aim is to prove that the global maximum of the long-time average of $z^4$ in the classical Lorenz system is attained on a symmetric periodic orbit and to give an explicit lower bound on the deficit for any invariant measure in terms of the integral of the truncated squared distance to that orbit. We also study preservation of optimality under perturbations of the parameters and the observable, and its loss for high powers of $z$.

Let $X=(x,y,z)^\top$ be the state, $\theta=(\sigma,\rho,\beta)$ the parameters, and $f_\theta$ the vector field in \eqref{eq:lorenz}. The notation $\varphi_t^\theta X$ denotes the state at time $t$ starting from $X$. When it exists, the global attractor $\A_\theta$ is a compact invariant set that attracts bounded sets of initial states. Let $\M_\theta$ denote the set of invariant probability measures. Such a measure gives a distribution of states that is preserved by the flow. By the chain rule, $L_fV=\nabla V\cdot f$ is the derivative of $V$ along solutions. For a continuous function $h:\R^3\to\R$, define
\begin{equation*}
\lambda_\theta(h)=\sup_{X\in\R^3}\limsup_{T\to\infty}
\frac1T\int_0^T h(\varphi_t^\theta X)\,\dd t .
\label{eq:problem}
\end{equation*}
Dividing the integral by $T$ gives the average over the observation time $T$. The limit superior accounts for possible fluctuations of the average as $T\to\infty$. The supremum is taken over all initial states. For $h=z^4$, our task is to construct a periodic orbit and show that its period average bounds the averages of all solutions from above.

\begin{figure}[htbp]
\centering
\includegraphics[width=0.93\linewidth]{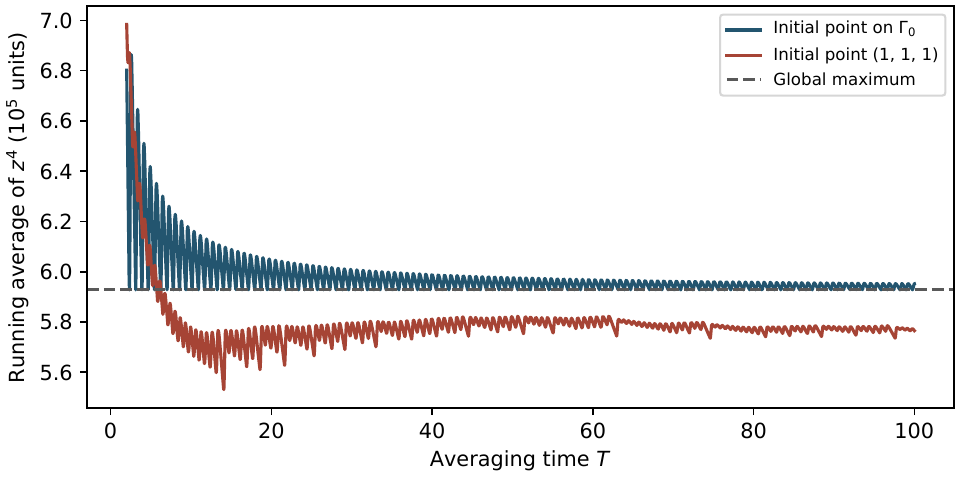}
\caption{Running average
$T^{-1}\int_0^T z(\varphi_t^{\theta_0}X)^4\,\dd t$.
The point $q(0)$ lies on the periodic orbit $\Gamma_0$. The solid curves were obtained by numerical integration. The horizontal dashed line marks the global maximum
$\lambda_{\theta_0}(z^4)$.}
\label{fig:lorenz-time-average}
\end{figure}

Figure~\ref{fig:lorenz-time-average} shows how the running average of $z^4$ varies with the averaging time for two initial states.

To estimate the absorbing region, we use the quadratic function $Y_\rho=y^2+(z-\rho)^2$~\cite{DoeringGibbon1995}. On differentiating $Y_\rho$, the terms $xy(\rho-z)$ and $xy(z-\rho)$ cancel. Completing the square in $z-\rho$ gives
\begin{equation}
\frac12\dot Y_\rho
=-Y_\rho-(\beta-1)(z-\rho)^2-\beta\rho(z-\rho)
\le -Y_\rho+\frac{\beta^2\rho^2}{4(\beta-1)}.
\label{eq:absorbing}
\end{equation}
Denote the constant on the right-hand side by $C_\rho$. It follows from \eqref{eq:absorbing} that
$Y_\rho(t)\le C_\rho+(Y_\rho(0)-C_\rho)e^{-2t}$.
This bounds $y,z$, and the linear equation $\dot x+\sigma x=\sigma y$ then bounds $x$. For $\sigma>0$ and $\beta>1$, solutions exist for all $t\ge0$ and enter a compact absorbing region. At $\theta=\theta_0$, we have $C_{28}=12544/15<837$. For $Z_{\mathrm{aux}}=z-x^2/(2\sigma)$, the equations give
$\dot Z_{\mathrm{aux}}+\beta Z_{\mathrm{aux}}=(1-\beta/(2\sigma))x^2$.
Along a complete bounded trajectory the initial-value term decays as the initial time tends to minus infinity. We obtain
\begin{equation}
z(t)-\frac{x(t)^2}{2\sigma}
=\left(1-\frac{\beta}{2\sigma}\right)
\int_0^\infty e^{-\beta s}x(t-s)^2\,\dd s .
\label{eq:zpositive}
\end{equation}
For $\beta<2\sigma$, this gives $z\ge0$ on the attractor. At the classical parameters \eqref{eq:classic_param}, we have $Y_{28}<837$ and $|y|<29$. If the maximum of $x$ on the attractor is at least 25, then $y=x$ at a point where it is attained, and $x(t-s)\ge29-4e^{\sigma s}>22$ on the preceding interval of length $1/20$. The lower bound follows by integrating $\dot x+\sigma x=\sigma y$ backward and using $y<29$. Substituting $x(t-s)>22$ for $0\le s\le1/20$ into \eqref{eq:zpositive} gives $z-x^2/(2\sigma)>18$. Then $x=y\ge25$ yields $z>49.25$ and $Y_{28}>25^2+(49.25-28)^2>837$, contradicting the upper bound. The vector field is invariant under changing the signs of $x,y$. Consequently, $|x|<25$ and $\A_{\theta_0}$ is contained in the compact set
\begin{equation}
K=\{\,|x|\le25,\quad x^2\le20z,\quad y^2+(z-28)^2\le837\,\}.
\label{eq:K}
\end{equation}

\begin{figure}[htbp]
\centering
\includegraphics[width=0.95\linewidth]{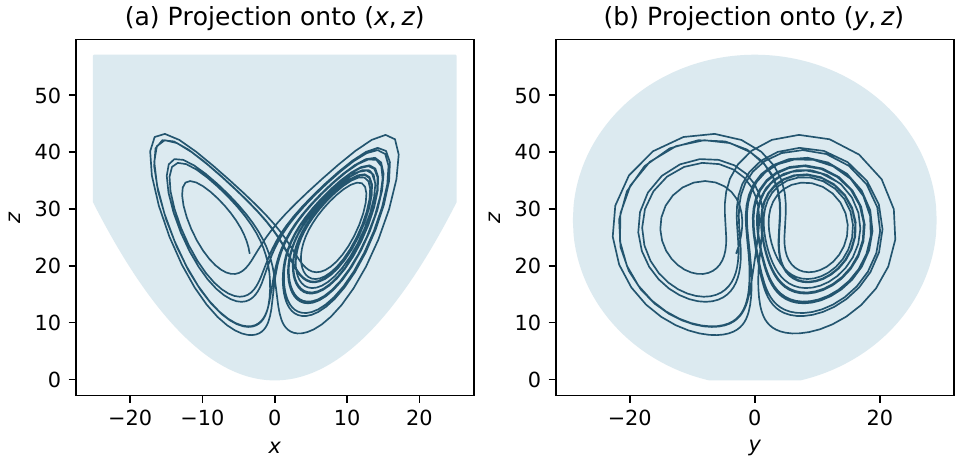}
\caption{Projections of the compact set $K$ onto the $(x,z)$ and $(y,z)$ planes (shaded). The thin curves are two projections of the same numerically computed trajectory segment.}
\label{fig:lorenz-compact-K}
\end{figure}

Figure~\ref{fig:lorenz-compact-K} shows how the constraints in \eqref{eq:K} determine the boundary of the compact set $K$ in two projections.

{Bounds on pointwise extrema of the coordinates on the global Lorenz attractor were obtained by polynomial optimization in \cite{Goluskin2020}. The relation between time averages and invariant measures is studied in ergodic optimization \cite{Jenkinson2006}. The passage to uniform bounds via invariant measures was studied in \cite{SturmanStark2000}.}

As in \cite{Tobasco2018}, for $\sigma>0$ and $\beta>1$, the maximization of time averages can be expressed in terms of invariant probability measures:
\begin{equation}
\lambda_\theta(h)=\max_{\mu\in\M_\theta}\int h\,\dd\mu .
\label{eq:measure-max}
\end{equation}
The empirical measure $T^{-1}\int_0^T\delta_{\varphi_t^\theta X}\,\dd t$ assigns to each region the fraction of time the trajectory spends there. Here $\delta_Y$ is the unit mass at $Y$. The integral of $h$ against this measure is the average over time $T$. Shifting the averaging window by a fixed time changes only the two end segments, whose relative contribution tends to zero. Thus any limit measure is invariant and gives the upper bound in \eqref{eq:measure-max}. Every invariant probability measure is supported on the attractor, since the flow carries a compact set of mass greater than $1-\varepsilon$ into any neighborhood of the attractor while preserving its mass. Compactness of the set of measures ensures that the maximum is attained. Ergodic decomposition gives a maximizing ergodic component, and the ergodic theorem implies that almost every trajectory in this component attains its average. This proves the reverse inequality.

Following \cite{FurtatVolume,FurtatDensity}, for a positive weight $w$ we define the weighted phase volume and weighted divergence:
\begin{equation}
\operatorname{Vol}_w(\Omega)=\int_\Omega w(X)\,\dd X,\qquad
\Div_w f=\frac{\Div(wf)}{w}
=\Div f+L_f\log w .
\label{eq:weighted}
\end{equation}
{Here $\Omega$ is a measurable region of phase space, and $\Div f$ is the ordinary divergence of the vector field.} For the transported volume,
$\frac{\dd}{\dd t}\operatorname{Vol}_w(\varphi_t \Omega)=
\int_{\varphi_t \Omega}(\Div_w f)w\,\dd X$ under the usual regularity assumptions, where $\varphi_t \Omega$ is the image of $\Omega$ under the flow of $f$. With $V=\log w$, the correction $L_fV$ changes pointwise values, and its integral against an invariant measure is zero. Indeed, averaging the time derivative gives the difference between the final and initial values of $V$ divided by the observation time. For a bounded trajectory, this ratio tends to zero.

\section{Exact maximum of the fourth moment}
\label{sec:maximum}

To construct the periodic orbit, we use the symmetry $S=\operatorname{diag}(-1,-1,1)$ of the Lorenz system, which changes the signs of $x$ and $y$ and leaves $z$ unchanged. It suffices to find a trajectory segment connecting an initial point to its symmetric image. The other half of the orbit is obtained by applying $S$ to this segment. Let $q(t)=\varphi_t^{\theta_0}(a,b,27)$ denote the solution of the Lorenz system with initial point $(a,b,27)$ on the section $z=27$. The solution $q(t)$ defines a symmetric periodic orbit if
\begin{equation}
q(\tau)=Sq(0),\qquad \tau>0 .
\label{eq:shooting}
\end{equation}
{In the shooting equation, $a$ and $b$ are the first two coordinates of the initial point, and $\tau$ is the travel time from this point to its symmetric image.} To localize a root of the shooting equation, we consider a cube $C$ of radius $2^{-162}$ centered at an approximate solution $(a,b,\tau)$. Interval verification shows that the cube contains exactly one root. We denote the corresponding periodic orbit by {$\qzero$ ($AB$ in the notation of \cite{Viswanath2003}, with period $T_0\approx1.56$). The chosen radius gives a rigorous bound} on the average of $z^4$ over this orbit to the required precision. The coordinates of the center are of the form $n_i^{\rm sh}/2^{384}$, where $n_i^{\rm sh}\in\mathbb Z$ and $i=1,2,3$. The interval estimates use the exact rational coordinates of the center. For reference, its rounded coordinates are
\[
{c_{\rm sh}\approx (13.76,\;19.58,\;0.78).}
\]
By symmetry, $Sq(t)$ and $q(t+\tau)$ solve the same equation with initial value $Sq(0)$. By uniqueness, they coincide. Since $S^2=I$, $2\tau$ is a period. Let $\mu_\Gamma$ denote the normalized time measure on the periodic orbit, and let $\av h_\Gamma$ denote the average with respect to this measure. For an $S$-invariant function, the two half-period averages coincide. {In this section, $f=f_{\theta_0}$. For an orbit $\Gamma$ of period $T_\Gamma$, the notation $\av h_\Gamma$ means
$T_\Gamma^{-1}\int_0^{T_\Gamma}h(q_\Gamma(t))\,\dd t$,
where $q_\Gamma(t)$ parameterizes $\Gamma$ in the time variable of the system. Symmetry of the observable means $h(SX)=h(X)$.}

\begin{figure}[htbp]
\centering
{\includegraphics[width=0.93\linewidth]{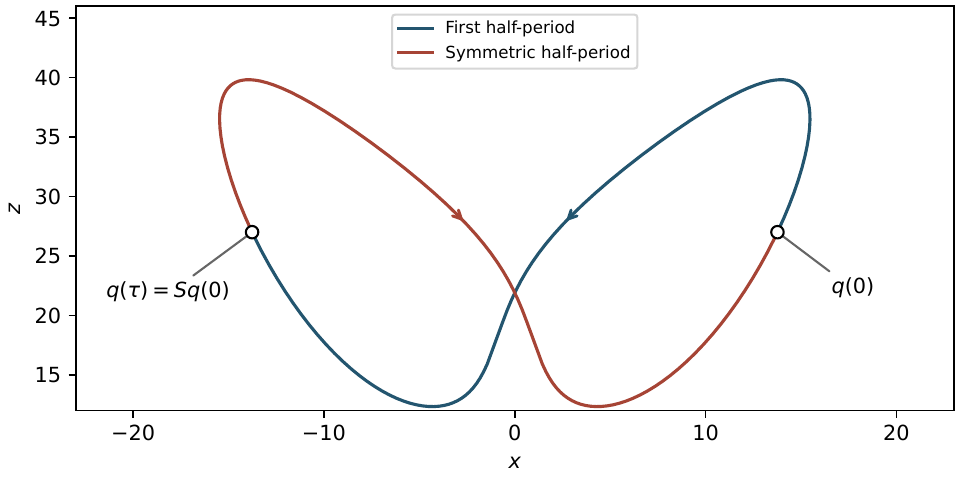}}
\caption{Numerically computed projection of the orbit $\Gamma_0$ onto the $(x,z)$ plane. Over time $\tau$ the trajectory moves from $q(0)$ to $Sq(0)$. Applying the symmetry $S$ to this segment gives the other half of the orbit. The arrows indicate the direction of motion.}
\label{fig:lorenz-shooting}
\end{figure}

The geometric meaning of the shooting condition \eqref{eq:shooting} is illustrated in Fig.~\ref{fig:lorenz-shooting}.

We show that the orbit $\qzero$ attains the maximal long-time average of $z^4$ and bound the deficit from this maximum below in terms of the mass an invariant measure assigns to points away from the orbit.

{We write $\dist(X,\Gamma)$ for the Euclidean distance to the orbit and $C^\infty$ for the class of smooth functions.}
\begin{theorem}
\label{thm:main}
At the classical parameters \eqref{eq:classic_param} of system \eqref{eq:lorenz}, the shooting equation \eqref{eq:shooting} has exactly one root in the cube $C$. For the corresponding orbit,
\begin{align}
\lambda_{\theta_0}(z^4)&=\av{z^4}_{\qzero},
\label{eq:exact}\\
592827.3384 &< \lambda_{\theta_0}(z^4) < 592827.3385.
\label{eq:value}
\end{align}
Let $D_\Gamma(X)=\min\{1,\dist(X,\Gamma)^2\}$. There exists $V_*\in C^\infty(\R^3)$, real analytic in a neighborhood of $\qzero$, such that on the compact set \eqref{eq:K},
\begin{equation}
z^4+L_{f_{\theta_0}}V_*-\lambda_{\theta_0}(z^4)
\le -2D_{\qzero}.
\label{eq:witness}
\end{equation}

Equality $z^4+L_{f_{\theta_0}}V_*=\lambda_{\theta_0}(z^4)$ holds precisely on $\qzero$. For every $\mu\in\M_{\theta_0}$,
\begin{equation}
\lambda_{\theta_0}(z^4)-\int z^4\,\dd\mu
\ge 2\int D_{\qzero}\,\dd\mu .
\label{eq:gap}
\end{equation}
The unique maximizing measure is $\mu_{\qzero}$.
\end{theorem}

\begin{proof}
We first enclose the orbit average. We then construct a correction that gives the same upper bound throughout $K$. The coincidence of the two bounds yields the exact maximum.

\textit{1. Verification of the periodic orbit.}
{Methods for rigorous integration of the system and its variational equations are described in
\cite{WilczakZgliczynski2011,KapelaEtAl2021}.}
The integrator represents intervals of the form $2^{-384}(a_{\rm int}\pm r_a)$ with integer $a_{\rm int},r_a$. With $D_0=2^{384}$, the product of intervals with centers $a_{\rm int},b_{\rm int}$ and radii $r_a,r_b$ is enclosed by an interval with center $\lfloor a_{\rm int}b_{\rm int}/D_0\rfloor$ and radius
\[
2+\left\lfloor\frac{|a_{\rm int}|r_b+r_a(|b_{\rm int}|+r_b)}{D_0}\right\rfloor .
\]
The terms $|a_{\rm int}|r_b$ and $r_a(|b_{\rm int}|+r_b)$ arise by expanding the product and bound the deviation from $a_{\rm int}b_{\rm int}$. The two additional units account for rounding the center and radius. The same principle is used when summing products of coefficients. {Here $a_{\rm int},b_{\rm int}$ are integer encodings of the interval centers, and $r_a,r_b$ encode their radii. The symbol $\lfloor u_{\rm rnd}\rfloor$ denotes the greatest integer less than or equal to $u_{\rm rnd}$.}

The orbit and its first variations are integrated using 1024 steps of length $\tau/1024$ and Taylor series of order 120. The complex disk used for the Cauchy estimate has radius $1/320$. If the initial state components have absolute value less than 42, the complex Picard operator maps the state ball of radius 60 into itself and is a contraction there. The bounds on the vector field and on the row-sum norm of its Jacobian are 5341 and 150, respectively, and also apply for $\|\theta-\theta_0\|_\infty\le 2^{-260}$. The variational columns with initial norm less than 1000 are bounded by 2000 on this disk. We compute $J(t)=\int_0^t z(s)^4\,\dd s$ and its derivatives $J_i$ with respect to the first two initial coordinates at the same time. The increments of $J$ and $J_i$ are bounded by $10^7$. The step-to-radius ratio is less than $1/4$. The Cauchy estimate bounds the tail terms by a geometric series whose sum beyond order $N$ is at most $10^7 2^{-2N}$. The input bounds are verified at every step. {Here $N$ is the Taylor order, $z(s)$ is the third coordinate of $q(s)$, and the first variations are the derivatives of the solution with respect to the initial coordinates $(a,b)$.}

Let $\mathcal H$ denote the residual in \eqref{eq:shooting}. For the cube $C$ of radius $r_0=2^{-162}$ centered at $c_{\rm sh}$ and the point matrix $M_0$, the following inequalities were verified:
\begin{equation}
\|M_0\mathcal H(c_{\rm sh})\|_\infty<r_0/2,\qquad
\sup_{\mathbf v\in C}\|I-M_0D\mathcal H(\mathbf v)\|_\infty<1/2.\label{eq:contraction}
\end{equation}
{Here $\mathcal H(a,b,\tau)=\varphi_\tau^{\theta_0}(a,b,27)
-S(a,b,27)^\top$, with the initial point interpreted as a column vector. The symbols $D\mathcal H$ and $I$ denote the Jacobian of the residual and the identity matrix, respectively, and $M_0$ is a fixed preconditioning matrix that approximates the inverse $D\mathcal H(c_{\rm sh})^{-1}$. The norm $\|\cdot\|_\infty$ is the maximum absolute component for vectors and the maximum absolute row sum for matrices.} Let $G_0(\mathbf v)=\mathbf v-M_0\mathcal H(\mathbf v)$. The first estimate bounds the displacement of the center, and the second bounds the distance between the images of two points. In particular, $\|G_0(\mathbf v)-c_{\rm sh}\|_\infty\le r_0/2+\|\mathbf v-c_{\rm sh}\|_\infty/2$. Thus $G_0$ is a contraction mapping the cube into itself and has a unique fixed point. The second estimate also implies invertibility of $M_0D\mathcal H$ and hence of $M_0$. The fixed point is therefore a root of $\mathcal H=0$. The condition $\dot z(0)>0$ excludes an equilibrium. Dividing the interval for $J(\tau)$ by the interval for $\tau>0$ encloses the orbit average between the bounds in \eqref{eq:value}.

\textit{2. Normal coordinates and the exterior bound.}
Away from the orbit, the polynomial $V$ suffices with a strict sign margin. Near the orbit, a correction depending on the nearest point on the trajectory is needed. We first verify that this point is uniquely determined. To verify the estimates continuously in time, we introduce cells $t=t_i+h_*u$, where $h_*=25/65536$ and $|u|\le1$. Each cell uses polynomials of degree nine in $u$ with a uniform remainder. Coefficient centers and remainders are measured in units of $2^{-72}$. Nine Picard iterations give a trial polynomial. Its residual is then bounded using the full input intervals. On the real cube of radius 50, both relevant operator norms of the Jacobian are bounded by 140, and $140h_*<1/2$. Thus the state error is at most twice the residual. A first-exit argument rules out leaving the cube during the interval under consideration. {Here $t_i$ is the center of the phase cell indexed by $i$, $h_*$ is its half-width, and $u$ is the dimensionless coordinate within the cell.}

To convert an input pair $(a_{\rm int},r_a)$ from scale $D_0$ to phase arithmetic at scale $D_{\rm ph}=2^{72}$, we truncate the center and add two units to the truncated radius. Let $L_{\rm ph}=2^{36}$ and write $a_{\rm int}=L_{\rm ph}i+\eta_a$ and $b_{\rm int}=L_{\rm ph}j+\eta_b$, where $0\le\eta_a,\eta_b<L_{\rm ph}$. Multiplication of the phase-model coefficients uses the inequality
\[
0\le \frac{a_{\rm int}b_{\rm int}}{D_{\rm ph}}-
\left(ij+\left\lfloor\frac{i\eta_b+j\eta_a}{L_{\rm ph}}\right\rfloor\right)<2 .
\]
The absolute values of the discarded terms of degree greater than nine are summed. The product of two models with remainders $e_{\rm a},e_{\rm b}$ also accounts for the bound
\[
e_{\rm a}(\|P_{\rm b}\|_1+e_{\rm b})+\|P_{\rm a}\|_1e_{\rm b}
\]
and two units of the phase scale for each coefficient product. Division by a positive integer and integration use separate truncation margins. {Here $P_{\rm a}$ and $P_{\rm b}$ are the polynomial parts of the two models, $\|\cdot\|_1$ is the sum of the absolute values of the coefficients of a polynomial, and $e_{\rm a}$ and $e_{\rm b}$ are uniform upper bounds on the absolute values of the remainders.}

Let $h=z^4$ and $\lambda=\av h_{\qzero}$. The exterior function $V$ is a polynomial of total degree ten:
\begin{equation}
V(X)=10^{-14}\sum_{i,j,k} c_{ijk}
 T_i(x/20)T_j(y/25)T_k((z-25)/25),
\label{eq:poly}
\end{equation}
where $T_j$ are the Chebyshev polynomials of the first kind and the coefficients $c_{ijk}$ are integers. The polynomial is invariant under the symmetry $S$, that is, $V(SX)=V(X)$. {Let $X^{\rm cov}_1,\ldots,X^{\rm cov}_{N_{\rm cov}}$ be centers on the lattice $2^{-10}\mathbb Z^3$. For the exterior verification, let $U$ be the union of closed balls of radius $r_{\rm cov}=51/32$ centered at $X^{\rm cov}_i$ and $SX^{\rm cov}_i$. In \eqref{eq:poly} the sum runs over nonnegative integers $i,j,k$ satisfying
$i+j+k\le10$.}

In the tube of radius $1.6$, we use the representation
\begin{equation*}
X=q(t)+d,\qquad F(t)\cdot d=0,\qquad F=q',\qquad {r_\perp}=|d|^2.
\label{eq:normal}
\end{equation*}
{The vector $d=X-q(t)$ is the normal displacement from the orbit, $F(t)=q'(t)$ is the tangent vector, and the prime denotes differentiation with respect to the phase $t$. For vectors, $|\cdot|$ denotes the Euclidean norm.} Here $t$ is the phase modulo $2\tau$. For the geometric verification, we use the phase models of $q$ and of the derivatives of the vector field. Uniqueness of the representation is established as follows. The interval bounds give $0<|F|<220$ and $|F|^2>4|F'|$ along the entire orbit. Thus the curvature of the orbit is less than $1/4$. For each pair of phase cells, we obtain either an upper bound of less than $6$ on the length of the connecting arc or a lower bound of at least $3.369$ on the distance between their center points. With half-width $25/65536$ and bound $|F|<220$, in the latter case the distance between any two points in the cells exceeds $3.2$. In the former case, for an arc of length $0<L<6$, the projection of the chord onto the initial unit tangent is at least $4\sin(L/4)>0.4L$. If normal segments of length at most $1.6$ from the endpoints of the arc intersected, that projection would be at most $1.6(L/4)=0.4L$. The contradiction rules out both intersection of normal segments and self-intersection of the orbit. The normal representation is therefore unique in the tube of radius $1.6$. Since the segment from the nearest point on the smooth compact orbit to $X$ is orthogonal to the orbit tangent, we have
$|d|=\dist(X,\qzero)$.

The interval estimates show that every center of the balls forming $U$ is at distance less than $0.002$ from $\qzero$. {Hence $U$ is contained in the tube of radius $51/32+0.002=1.59575<1.6$.}
\begin{equation}
H=|F|^2-F'\cdot d>0,\qquad H<67760 ,
\label{eq:H}
\end{equation}
where the latter bound follows from $H<(1+1.6/4)220^2$. By the implicit function theorem, $H>0$ ensures that the phase is smooth. {The quantity $H$ is the negative phase derivative of $F(t)\cdot(X-q(t))$ with $X$ fixed.}

The exterior polynomial is expressed in the tensor-product Bernstein basis of degree eleven in each variable on the box $[0,32]\times[-32,32]\times[0,64]$. Symmetry covers the other half of the domain. Cells that do not intersect $K$ are discarded. Cells contained in one of the balls are left for verification within the tube. On each remaining cell, the largest Bernstein coefficient bounds the polynomial from above. Since the basis functions are nonnegative and sum to one, the polynomial value is a weighted average of its coefficients. {The verification run checked $19\,085$ nodes of the subdivision tree.}

{In the verification run, upper bounds on the coefficients were stored in units of $10^{-7}$. The verifier returned the upward-rounded bound $-3.5034022$. Bisection used the de Casteljau algorithm with upward rounding. On cells crossing the boundary $y^2+(z-28)^2=837$, the verifier could also test the residual with the addition of $m_{\rm out}[837-y^2-(z-28)^2]$, where $m_{\rm out}\ge0$. This term is nonnegative on $K$, and the upper bound is verified using integer arithmetic. For the original residual, we obtain}
\begin{equation}
h+L_{f_{\theta_0}}V-\lambda_{\theta_0}(z^4){\le -3.50027}
\qquad \text{on }K\setminus U.
\label{eq:outer}
\end{equation}

\textit{3. Matching the value and gradient on the orbit.}
In the core of the tube, the residual must vanish on the orbit and decrease quadratically with distance from it. We therefore cancel its value and the term linear in the normal displacement. Let $A(t)=Df(q(t))$ and $s_{\rm ph}(t)=\lambda t-J(t)$. Then $s_{\rm ph}'=\lambda-h(q)$ enforces equality on the orbit. To cancel the linear term, we specify the gradient of the corrected function using the adjoint vector $p_{\rm adj}$:
\begin{equation}
p_{\rm adj}'=-A^\top p_{\rm adj}-\nabla h(q),\qquad p_{\rm adj}(\tau)=Sp_{\rm adj}(0),\qquad
p_{\rm adj}\cdot F=\lambda-h(q).
\label{eq:adjoint}
\end{equation}
{Here $A(t)$ is the Jacobian of the vector field along the orbit, and $p_{\rm adj}(t)$ is the adjoint vector used to prescribe the gradient of the auxiliary function on the orbit.} Let $\Xi_i(t)=\partial_{X_i}\varphi_t(q(0))$ and $J_i(t)=\int_0^t\nabla h(q)\cdot \Xi_i\,\dd s$ for $i=1,2$. The conditions
\begin{equation}
(e_i-S\Xi_i(\tau))\cdot p_{\rm adj}(0)=J_i(\tau)\quad(i=1,2),
\qquad F(0)\cdot p_{\rm adj}(0)=\lambda-h(q(0))
\label{eq:adjointinit}
\end{equation}
determine $p_{\rm adj}(0)$.
{Here $e_i$ is coordinate basis vector $i$, $X_i$ is component $i$ of the initial state, and $F_z$ is the third component of the tangent vector $F$. System \eqref{eq:adjointinit} uniquely determines $p_{\rm adj}(0)$. Its invertibility was verified by interval elimination.} The identities $(p_{\rm adj}\cdot \Xi_i)'=-\nabla h(q)\cdot \Xi_i$ and $(p_{\rm adj}\cdot F+h(q))'=0$ follow from the product rule. Integrating the first over a half-period gives the first two conditions of \eqref{eq:adjointinit}, and the second identity gives the condition on the inner product with the tangent. The vectors $\Xi_1,\Xi_2,F$ form a basis because $F_z(0)\ne0$ and the variational flow is invertible. Symmetry gives $p_{\rm adj}(t+\tau)=Sp_{\rm adj}(t)$ and $s_{\rm ph}(t+\tau)=s_{\rm ph}(t)$.

The additional contributions of the state error to the models for $p_{\rm adj}$ and $s_{\rm ph}$ are bounded by $h_*(3m_{\rm adj}+31000)\|e_q\|_\infty$ for the adjoint equation and by $510000h_*\|e_q\|_\infty$ for $s_{\rm ph}$, where $m_{\rm adj}$ bounds the norm of the trial adjoint polynomial. A safety factor of two is also used for both equations. {The vector $e_q$ denotes the error in the phase model of the state, and $\|e_q\|_\infty$ is a uniform cellwise bound on the maximum absolute value of its components.}

Define
\begin{equation}
\begin{split}
R&=h+L_fV-\lambda,\qquad P=p_{\rm adj}-\nabla V(q),\\
w_0&=s_{\rm ph}-V(q)+V(q(0))-\frac{49}{5000},\qquad
W=w_0+P\cdot d,\\
\chi({r_\perp})&=\max\{0,\min\{1,(64-25{r_\perp})/39\}\}.
\end{split}
\label{eq:correction}
\end{equation}
{Here $R$ is the residual for the exterior function, $P$ is the correction to its gradient on the orbit, $w_0$ is the correction to its value, and $\chi$ is a cutoff function of the squared normal distance ${r_\perp}$.} Inside the tube set $V_{\rm cr}=V+\chi W$, and outside set $V_{\rm cr}=V$. Figure~\ref{fig:lorenz-cutoff} shows how the cutoff reduces the contribution of $W$ as the distance from the orbit increases.

\begin{figure}[htbp]
\centering
{\includegraphics[width=0.95\linewidth]{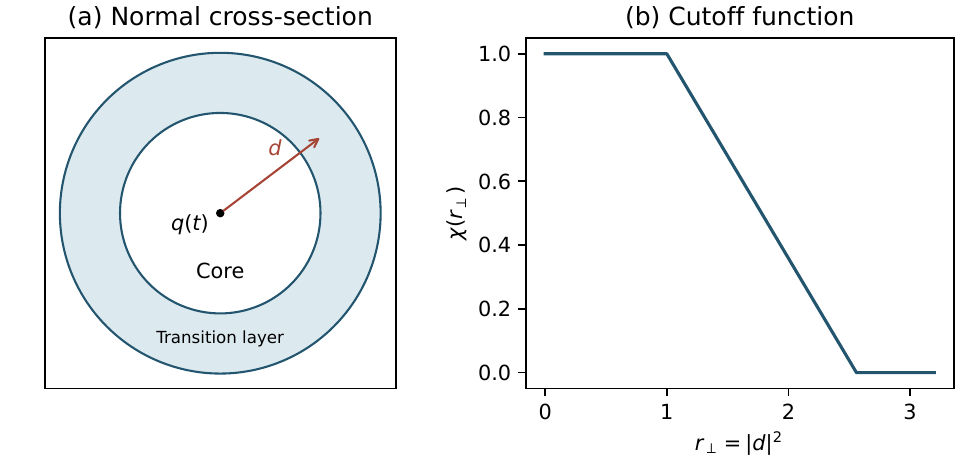}}
\caption{(a) Normal cross-section of the tube at $q(t)$. The vector $d=X-q(t)$ lies in the plane perpendicular to $F(t)$. (b) Piecewise linear cutoff $\chi$ from \eqref{eq:correction}. The full correction is applied when ${r_\perp}=|d|^2\le 1$, and it vanishes when ${r_\perp}\ge 64/25$.}
\label{fig:lorenz-cutoff}
\end{figure}

To differentiate the correction along the flow, we use the identities $w_0'=P\cdot F=-R(q)$ and $P'=-A^\top P-\nabla R(q)$. The second follows from $\nabla L_f V(q)=A^\top\nabla V(q)+D^2V(q)F$. Write
\[
{\mathcal N=(0,-d_1d_3,d_1d_2)^\top,\qquad \Delta f=Ad+\mathcal N,\qquad}
G=F\cdot{\Delta f}+F'\cdot d,\qquad R_1=\nabla R(q)\cdot d .
\]
{Here $d_i$ are the components of $d$, $\mathcal N$ is the quadratic part of the change in the vector field, and $\Delta f=f(q+d)-f(q)$ is the full change. The symbol $D^2V$ denotes the Hessian of $V$.} To determine how $t$ and $d$ vary along a solution, differentiate $X=q(t)+d$ and the condition $F(t)\cdot d=0$. Substituting $\dot d=f(X)-F\dot t$ into the second equality eliminates $\dot d$ and gives
\[
\dot t=1+G/H,\qquad \dot d={\Delta f}-FG/H,\qquad {\dot r_\perp}=2d\cdot{\Delta f} .
\]
{In these relations, $\dot t$ is the rate of change of the phase of the nearest point on the orbit along the trajectory through $X$.} Hence in the core of the tube we obtain the exact expression
\begin{equation}
\begin{split}
E
&=H\bigl(h+L_f(V+W)-\lambda\bigr)\\
&=H\bigl[R(q+d)-R(q)-R_1+P\cdot{\mathcal N}\bigr]
  +G\bigl[-P\cdot Ad-R_1\bigr].
\end{split}
\label{eq:E}
\end{equation}
In the transition layer $1\le {r_\perp}\le64/25$, the full residual satisfies
\begin{equation}
\begin{split}
B
&=39H\bigl(h+L_f V_{\rm cr}-\lambda\bigr)\\
&=(64-25{r_\perp})E+(25{r_\perp}-25)HR(q+d)-50WH\,d\cdot{\Delta f} .
\end{split}
\label{eq:B}
\end{equation}
In \eqref{eq:E}, the difference $R(q+d)-R(q)-R_1$ starts at second order in $d$, as does {$\mathcal N$}. Both factors of the second product vanish at $d=0$. Thus the square of the scale $l$, to which $|d|$ is proportional, can be canceled before checking the sign. In \eqref{eq:B}, the first two terms blend the interior and exterior residuals. The final term arises from the product rule $L_f(\chi W)=\chi L_fW+W L_f\chi$ and requires a separate estimate.

\textit{4. Sign verification, gluing, and smoothing.} For computational verification, the normal displacement is represented in one of eight sectors by $d=l(\pm u_1\pm \omega u_2)$, or by interchanging $u_1,u_2$, where $0\le \omega\le1$. The normal basis on each cell satisfies
\begin{equation}
0.97l^2(1+\omega^2)\le|d|^2\le1.03l^2(1+\omega^2).
\label{eq:gram}
\end{equation}
{The vectors $u_1,u_2$ form a basis of the normal plane. The scalar $l$ sets the scale of the displacement, and $\omega$ is the ratio of the smaller coefficient magnitude to the larger one.} The construction by cross products ensures orthogonality to $F$. Nondegeneracy and the scale of the basis follow from the interval verification of \eqref{eq:gram} using the Gram matrix.

For the monomial $u^j$ on $[-1,1]$, the coefficient indexed by $i$ in the degree-nine Bernstein basis is
\[
\frac{1}{\binom9j}
\sum_{j_0}(-1)^{j-j_0}\binom{i}{j_0}\binom{9-i}{j-j_0}.
\]
{Here $j_0$ is an integer summation index, and a binomial coefficient is taken to be zero if its lower index is outside the range from zero to its upper index.} All denominators divide 2520. Let $e$ be an upper bound, rounded upward to a multiple of $10^{-4}$, on the norm of the deviation of the Gram matrix from the identity on the current phase cell. For the supplied certificate, $e\le0.0063$. The bounds $(1\pm e)l^2(1+\omega^2)$ are used to discard boxes. A rectangle in the transition layer is discarded if its lower bound on $|d|^2$ exceeds $64/25$ or its upper bound is less than $1$. Verification uses $0\le l\le66/64$ in the core and $44/64\le l\le105/64$ in the transition layer. The grid coordinates are stored in units of $2^{-22}$, allowing up to 16 bisections along each spatial axis without geometric rounding. When needed, the phase Bernstein coefficients are subdivided by the de Casteljau algorithm to a depth of four. If this is insufficient, the original phase models are restricted to the two halves of the cell and the polynomials are recomputed on each half. Up to two levels of this subdivision are allowed. The verifier reports failure if the permitted subdivisions are exhausted. Compilation enables trapping on signed integer overflow.

Introduce the strengthened polynomials $E_2=E+2|d|^2H$ and $B_2=B+78H$. For $E_2$, division by $l^2$ is carried out symbolically before bounding. After conversion in time and normal coordinates to the Bernstein basis, upper bounds on the coefficients are stored in units of $1/16$. The uniform model remainder is added to each time coefficient. All the upper bounds used on an accepted rectangle are strictly negative and therefore at most $-1/16$. The convex-hull property of the Bernstein basis gives $E_2/l^2\le-1/16$ in the core and $B_2\le-1/16$ in the transition layer. Both adjacent formulas are checked on their common boundaries. Equations \eqref{eq:H} and \eqref{eq:gram} give
\begin{equation}
h+L_f V_{\rm cr}-\lambda
\le
\begin{cases}
-\left(2+\dfrac{1}{16\cdot2.06\cdot67760}\right)r_\perp,
    & r_\perp\le1,\\[5pt]
-2-\dfrac{1}{16\cdot39\cdot67760},
    & 1\le r_\perp\le64/25,\\[5pt]
-3.50027, & \dist(X,\qzero)\ge1.6,\quad X\in K .
\end{cases}
\label{eq:piecewise}
\end{equation}
Off the orbit, each of the three estimates is strictly stronger than the bound $-2D_{\qzero}$. The margin relative to this bound is bounded away from zero near both corners of the cutoff. The residual is zero on the orbit.

The tube can be extended slightly because the normal map is nonsingular and injective on the compact disk bundle of radius $1.6$. If injectivity failed for every increase in radius, two sequences of distinct preimages of the same image would have a common limit, contradicting local invertibility at that limit. Convolve $\chi({r_\perp})$ with an even smooth kernel of unit mass supported on $[-\varepsilon,\varepsilon]$. The convolution preserves the affine segments outside the two $\varepsilon$-neighborhoods of the corners. Within these neighborhoods, its values converge to those of $\chi$, and its derivative lies between the two one-sided slopes. The limiting residual as $\varepsilon\to0$ lies between the two verified residuals because it is affine in the slope. By compactness, the bound $-2D_{\qzero}$ is preserved for sufficiently small $\varepsilon$. The resulting function $V_*$ is globally smooth and analytic in the smaller tube where the cutoff is identically one. Thus \eqref{eq:witness} holds.

\textit{5. The maximum and uniqueness of the measure.} The integral of a total derivative against an invariant measure is zero. Integrating \eqref{eq:witness} therefore gives \eqref{eq:gap}. On $\qzero$ the right-hand side is zero, and the average on this orbit is $\lambda$ by definition. The upper bound is thus attained and \eqref{eq:exact} follows. For any measure attaining the maximum, the integral of the nonnegative function $D_{\qzero}$ would be zero, so the measure would be supported on $\qzero$. A periodic orbit carries a unique invariant probability measure, since averaging any continuous function over a period gives the same value at every point of the orbit. Formula \eqref{eq:measure-max} transfers the result to the supremum of the time averages.
\end{proof}

\begin{figure}[htbp]
\centering
{\includegraphics[width=0.93\linewidth]{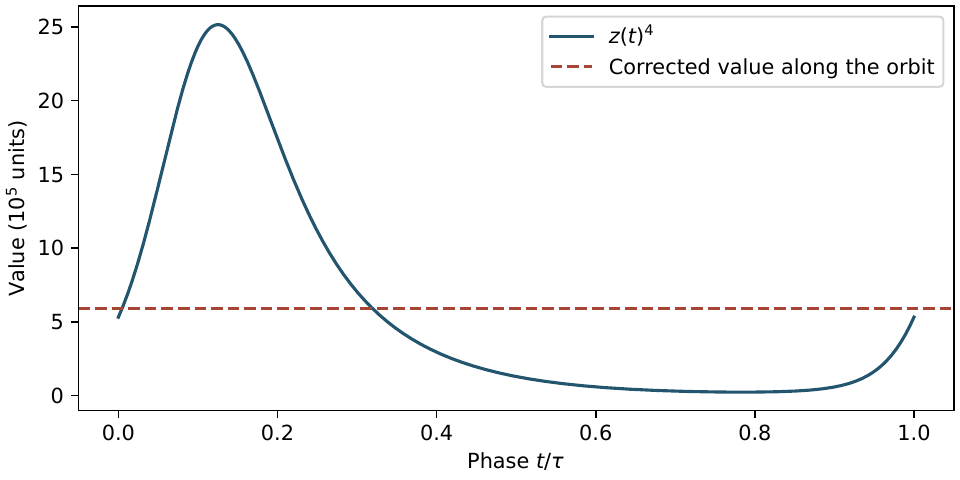}}
\caption{Numerical profile of $z(t)^4$ over half the period of the orbit $\Gamma_0$ (solid curve). The horizontal dashed line corresponds to the exact equality
$z(t)^4+L_{f_{\theta_0}}V_*(q(t))=\lambda$,
where $\lambda=\lambda_{\theta_0}(z^4)$. The other half-period gives the same profile because $z(t+\tau)=z(t)$.}
\label{fig:lorenz-orbit-equality}
\end{figure}

Figure~\ref{fig:lorenz-orbit-equality} shows that adding the derivative $L_{f_{\theta_0}}V_*$ to $z^4$ along the orbit $\Gamma_0$ gives a constant equal to the orbit average.

We show that there exists a smooth positive weight for which the pointwise upper bound is attained on the periodic orbit $\qzero$.
\begin{corollary}
\label{cor:weight}
For $\theta=\theta_0$, we have
\begin{equation}
\lambda_{\theta_0}(z^4)
=\min_{\substack{w\in C^\infty(\R^3)\\w>0}}\;
\max_{X\in K}
\left[z^4(X)+\Div_w f_{\theta_0}(X)+\frac{41}{3}\right].
\label{eq:minmax}
\end{equation}
The minimum is attained by the weight $w_*=\exp V_*$. For $w_*$, the set of maximizing points in \eqref{eq:minmax} is precisely $\qzero$.
\end{corollary}

\begin{proof}
Since $\Div f_{\theta_0}=-41/3$, it follows from \eqref{eq:weighted} that
$z^4+\Div_w f_{\theta_0}+\frac{41}{3}
=z^4+L_{f_{\theta_0}}\log w$.
For $w=w_*=\exp V_*$, the right-hand side coincides with the expression bounded in \eqref{eq:witness}. Integrating the expression in square brackets against $\mu_{\qzero}$ gives $\lambda_{\theta_0}(z^4)$ for every $w$. The upper bound and the equality set follow from \eqref{eq:witness}.
\end{proof}

\begin{figure}[htbp]
\centering
\includegraphics[width=0.93\linewidth]{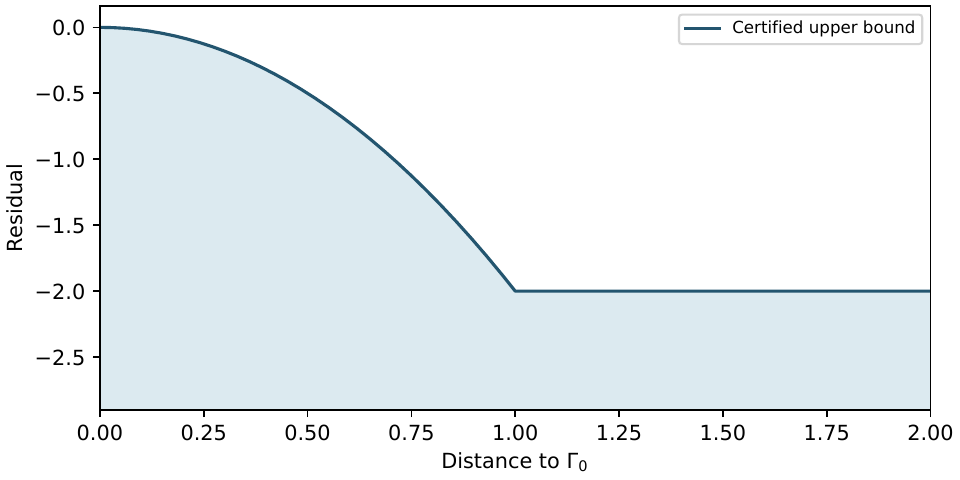}
\caption{Upper bound on the residual
$z^4+L_{f_{\theta_0}}V_*-\lambda_{\theta_0}(z^4)$
on the compact set $K$ as a function of the distance to $\Gamma_0$. The solid line represents the right-hand side of \eqref{eq:witness}, and the shading shows the values allowed by this estimate. The residual vanishes precisely on $\Gamma_0$.}
\label{fig:lorenz-residual-bound}
\end{figure}

Figure~\ref{fig:lorenz-residual-bound} illustrates the estimate \eqref{eq:witness}. Near the orbit, the upper bound on the residual decreases quadratically with the distance to the orbit.

We show that if the average of $z^4$ with respect to an invariant measure is close to the maximum, most of its mass lies near the periodic orbit $\qzero$. {Let $r>0$ be a distance threshold and $\epsilon\ge0$ the allowed deficit. Weak convergence means convergence of integrals of continuous functions on a common compact set.}
\begin{corollary}
{For every $r>0$} and every $\mu\in\M_{\theta_0}$ with $\int z^4\,\dd\mu\ge\lambda_{\theta_0}(z^4)-\epsilon$,
\[
\mu\{X:\dist(X,\qzero)\ge {r}\}
\le\frac{\epsilon}{2\min\{1,{r}^2\}} .
\]
In particular, for $r\ge1$ the mass is at most $\epsilon/2$. If $\int z^4\,\dd\mu_j\to\lambda_{\theta_0}(z^4)$, then $\mu_j$ converges weakly to $\mu_{\qzero}$. For a trajectory whose time average of $z^4$ converges to $\lambda_{\theta_0}(z^4)$, the empirical measures also converge weakly to $\mu_{\qzero}$.

\end{corollary}
\begin{proof}
On the set $\dist(X,\qzero)\ge {r}$, we have $D_{\qzero}\ge\min\{1,{r}^2\}$. Hence \eqref{eq:gap} bounds the mass of this set. Any limit measure of a maximizing sequence, including a limit of the empirical measures of the stated trajectory, attains the maximum and, by uniqueness, equals $\mu_{\qzero}$.
\end{proof}

\begin{figure}[htbp]
\centering
\includegraphics[width=0.93\linewidth]{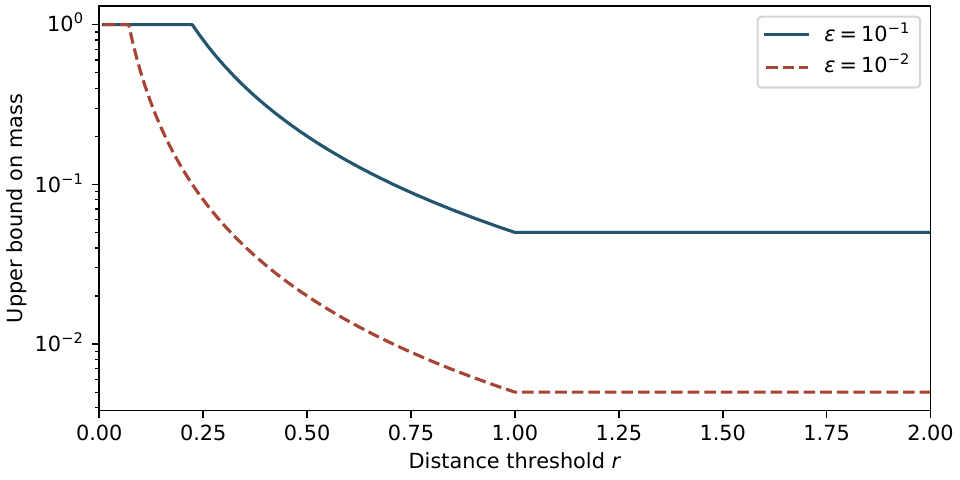}
\caption{Upper bound on the mass of the set $\{X:\dist(X,\Gamma_0)\ge {r}\}$ for $\epsilon=10^{-1}$ and $\epsilon=10^{-2}$. In plotting the curves, the bound on the mass of any set was capped at one.}
\label{fig:lorenz-measure-localization}
\end{figure}

Figure~\ref{fig:lorenz-measure-localization} shows how the upper bound on the mass outside the {$r$-neighborhood} of the orbit depends on {the radius $r$} and the allowed deficit $\epsilon$.

Table~\ref{tab:verify} summarizes the verification for the fourth moment, including the checks on the parameter cube used below~\cite{FurtatLorenzCode2026}.

\begin{table}[tb]
\centering
\caption{Computational bounds for $z^4$.}\label{tab:verify}
\small
\begin{tabular}{@{}>{\raggedright\arraybackslash}p{0.39\linewidth}>{\raggedright\arraybackslash}p{0.54\linewidth}@{}}
\toprule
Component verified & Result \\
\midrule
{Shooting and adjoint data} & Cube of radius $2^{-162}$ in the shooting variables, with preconditioned residual at the center less than $r_0/2$ \\
{Normal geometry} & Unique normal representation in a tube of radius $1.6$, $H<67760$, and center deviations less than $0.002$ \\
{Exterior region} & {Residual at most $-3.50027$ at the central parameters, $19\,085$ subdivision nodes} \\
{Core and transition layer} & $E_2/l^2\le-1/16$ and $B_2\le-1/16$, checked on 1025 phase cells covering a half-period \\
{Parameter cube} & Radius $2^{-260}$, strict local estimates verified uniformly \\
\bottomrule
\end{tabular}
\end{table}

\section{Robustness under perturbations of the parameters and observable}
\label{sec:robustness}

We give a range of perturbations of the parameters $\sigma$, $\rho$, and $\beta$ about \eqref{eq:classic_param} for which the continuation of the periodic orbit $\qzero$ still attains the maximal long-time average of $z^4$. {Let $\Gamma_\theta$ denote the image of the continued periodic trajectory at parameters $\theta$.}
\begin{theorem}
\label{thm:param}
For every $\theta$ satisfying $\|\theta-\theta_0\|_\infty\le2^{-260}$, there exists a continuation $\Gamma_\theta$ of the orbit $\qzero$ in the same initial cube. For $z^4$, estimate \eqref{eq:gap} holds with the same coefficient $2$ after replacing $\theta_0,\qzero$ by $\theta,\Gamma_\theta$. In particular, $\lambda_\theta(z^4)=\av{z^4}_{\Gamma_\theta}$, and the maximizing measure is unique.

\end{theorem}

\begin{proof}
{See also the last row of Table~\ref{tab:verify} for the parameter-cube verification.} Set $\delta_\theta=2^{-260}$ and let each parameter vary over an interval of radius $\delta_\theta$ centered at its unperturbed value. Both contraction bounds in \eqref{eq:contraction} hold throughout the parameter cube with the same matrix $M_0$. Hence for every $\theta$ in the cube, the shooting equation has a unique solution in $C$. Invertibility of the derivative with respect to the initial data and time gives a smooth continuation $\Gamma_\theta$. The integration and the complex tail use the same bounds as in the proof of Theorem~\ref{thm:main}.

Invertibility of system \eqref{eq:adjointinit} on the entire parameter cube was verified by interval elimination. The interval estimates also establish uniqueness of the normal representation in the tube of radius $1.6$ and yield the upper bounds $E_2/l^2\le-1/16$ and $B_2\le-1/16$ in the corresponding regions. The phase matching uses $\lambda=\av{z^4}_{\Gamma_\theta}$. It remains to extend the exterior bound \eqref{eq:outer} obtained at $\theta=\theta_0$ to the attractor at perturbed parameters.

Estimate \eqref{eq:absorbing} gives $\sup_{\A_\theta}Y_\rho<836.5$. In particular, $|y|<29$ and $Y_{28}<837$, and the same argument based on \eqref{eq:zpositive} gives $|x|<25$ and $x^2\le2\sigma z$. For $X\in\A_\theta$, set
\[
X^\flat=(x\min\{1,\sqrt{10/\sigma}\},y,z).
\]
We change only $x$ to restore the constraint $x^2\le20z$. If $\sigma>10$, then $(x^\flat)^2=(10/\sigma)x^2\le20z$. This gives $X^\flat\in K$ and $|X-X^\flat|\le25\delta_\theta$. For $X$ outside the tube of radius $1.6$ around $\Gamma_\theta$, the point $X^\flat$ is outside $U$ because every center of $U$ stays within $0.002$ of $\Gamma_\theta$.

On the cube $[-64,64]^3$, the normalized arguments in \eqref{eq:poly} have absolute value less than $4$. The recurrence for $T_j$ shows that the sum of the absolute values of its coefficients is at most $3^j$. Using the degrees and absolute values of the coefficients in \eqref{eq:poly} gives the common upper bound $10^{25}$ on the absolute value of $V$ and of all its first and second partial derivatives on this cube. The components of the vector field and the entries of its Jacobian can be bounded in absolute value by $10^5$. In addition,
$\|f_\theta-f_{\theta_0}\|_\infty\le128\delta_\theta$.
Consequently,
\[
\left|(h+L_{f_\theta}V)(X)-(h+L_{f_{\theta_0}}V)(X^\flat)\right|
\le10^{40}\delta_\theta<10^{-3}.
\]
{The estimate $\|f_\theta-f_{\theta_0}\|_\infty$ takes the supremum over the stated cube of the maximum absolute component of the difference of the vector fields.} As $\theta$ varies, the average on the continued orbit remains in the same interval \eqref{eq:value} of width $10^{-4}$. Thus both the expression $h+L_fV$ and the average subtracted from it change when transferring the exterior bound. Their combined error is less than $10^{-3}+10^{-4}$, so the exterior residual remains below $-3.49$. The local bounds \eqref{eq:piecewise} remain valid inside the tube. {The radius $2^{-260}$ specifies the certified neighborhood for this implementation and establishes persistence of optimality under perturbation. The size of the actual optimality region remains open.}

Hence the attractor retains three estimates of the form \eqref{eq:piecewise} with an exterior bound of $-3.49$. The smoothing from the proof of Theorem~\ref{thm:main} preserves the residual bound $-2D_{\Gamma_\theta}$. Integrating against an invariant measure gives the parameter-dependent version of \eqref{eq:gap}. The measure $\mu_{\Gamma_\theta}$ attains the bound. Strict decrease off $\Gamma_\theta$ forces any maximizing measure to be supported on this orbit, which carries a unique invariant probability measure.
\end{proof}

{With radius $\delta_\theta=2^{-260}$, the interval estimates preserve the strict inequalities in the optimality certificate. The radius is represented exactly and equals $2^{124}$ steps of the binary grid of step size $2^{-384}$. If only the reduced Rayleigh number $\rho$ varies, with $\sigma=10$ and $\beta=8/3$ fixed, global optimality of the continued orbit and uniqueness of the maximizing measure hold throughout $\rho\in[28-\delta_\theta,28+\delta_\theta]$.}


We now consider perturbations of the observable and the sensitivity of the maximum.
\begin{proposition}\label{prop:pert}
There is a neighborhood of $(\theta_0,z^4)$ in the product of the parameter space and the space of $S$-invariant $C^3$ observables on which
\[
\lambda_\theta(h)=\av h_{\Gamma_\theta}.
\]
The norm on the observable is taken on a fixed compact set containing the common absorbing region and the tube. The maximizing measure is unique, and a bound of the form \eqref{eq:gap} holds with a common positive constant.
\end{proposition}
{Here $C^3$ denotes the class of functions with continuous partial derivatives through order three.}
\begin{proof}
By the implicit function theorem applied to \eqref{eq:shooting}, the continuation $\Gamma_\theta$ depends smoothly on the parameters. Transport $V_*$ to a tubular neighborhood of the new orbit using a smooth identification of phases and normal coordinates. System \eqref{eq:adjointinit} is invertible at the original point and remains so in a neighborhood. Thus the value and gradient on the new orbit can be corrected using \eqref{eq:adjoint} and the integral of $\lambda-h(q)$. The differences between the new and transported data are small in $C^3$ as functions of the phase. At the original point they vanish after choosing an additive constant. Extend the correction linearly in the normal coordinates as in \eqref{eq:correction} and multiply by a smooth cutoff. The resulting residual and its first normal derivative vanish on the new orbit. The difference between the new and original residuals in common coordinates also has zero constant and linear terms. For a small perturbation its second derivatives are small, so Taylor's theorem bounds the difference by $o(1)|d|^2$. The original strict quadratic decrease persists in a smaller tube.

Outside this tube, the original estimate has a strict uniform margin on the attractor. The attractors are upper semicontinuous in the parameters in the region under consideration. Indeed, by \eqref{eq:absorbing} complete bounded trajectories remain in a common compact set. Any sequence of such trajectories has a subsequence converging on each finite time interval to a complete bounded trajectory of the limiting system. Hence the strict exterior margin persists under a small perturbation. Integration gives the claim.
\end{proof}

For a fixed $S$-invariant $g$, Proposition~\ref{prop:pert} immediately implies
\begin{equation*}
\lambda_{\theta_0}(z^4+\varepsilon g)
=\lambda_{\theta_0}(z^4)+\varepsilon\av g_{\qzero}
\quad\text{for sufficiently small }|\varepsilon|.
\label{eq:affine}
\end{equation*}
{Here $g$ is the added observable and $\varepsilon$ is its amplitude.} {Consider differentiable families $f_\varepsilon=f_{\theta(\varepsilon)}$ in the class \eqref{eq:lorenz} and $S$-invariant $h_\varepsilon$ in the neighborhood specified in Proposition~\ref{prop:pert}. Let $g_f=\partial_\varepsilon f_\varepsilon|_0$ and $g_h=\partial_\varepsilon h_\varepsilon|_0$. In particular,
$g_f=(\sigma'_0(y-x),\rho'_0 x,-\beta'_0 z)^\top$.
The globally optimal value then satisfies}
\begin{equation}
\left.\frac{\dd\lambda_\varepsilon}{\dd\varepsilon}\right|_{\varepsilon=0}
=\frac1\tau\int_0^\tau
\bigl[g_h(q(t))+p_{\rm adj}(t)\cdot g_f(q(t))\bigr]\,\dd t .
\label{eq:sensitivity}
\end{equation}
{Here $g_f$ and $g_h$ are the first variations of the vector field and the observable with respect to $\varepsilon$. Remainders $o(\varepsilon)$ tend to zero after division by $|\varepsilon|$. The quantity $\lambda_\varepsilon$ is the maximal average of $h_\varepsilon$ for the field $f_\varepsilon$. In the derivation below, $q_\varepsilon$ is the continued periodic trajectory and $\tau_\varepsilon$ is its half-period.} Differentiate
$\tau_\varepsilon\lambda_\varepsilon=\int_0^{\tau_\varepsilon}h_\varepsilon(q_\varepsilon)\,\dd t$.
There are two contributions under the integral: the change in the observable itself, $g_h(q)$, and the change in the trajectory, $\nabla h(q)\cdot\xi$. The adjoint equation expresses the second contribution in terms of $g_f$ without computing $\xi$ throughout the interval. If $\xi=\partial_\varepsilon q_\varepsilon|_0$, then $\xi'=A\xi+g_f(q)$ and $\xi(\tau)+F(\tau)\tau'=S\xi(0)$. After integration by parts, the boundary term together with the variation of the upper limit gives $(p_{\rm adj}(\tau)\cdot F(\tau)+h(q(\tau)))\tau'=\lambda\tau'$. This proves \eqref{eq:sensitivity}.

Using the equation for $\dot z$, we relate the long-time average of the mixed moment $xyz^3$ to the average of $z^4$ and obtain its exact maximum.
\begin{corollary}
\label{cor:mixed}
On the parameter cube of Theorem~\ref{thm:param}, the unique maximizing measure for $xyz^3$ is $\mu_{\Gamma_\theta}$, and
\[
\lambda_\theta(xyz^3)=\beta\,\lambda_\theta(z^4).
\]
\end{corollary}
\begin{proof}
The equation for $z$ gives $xyz^3=\beta z^4+\tfrac14L_{f_\theta}(z^4)$. The integral of the last term is zero for any invariant probability measure. Since $\beta>0$, the sets of maximizing measures coincide. A smooth auxiliary function for the mixed moment is $\beta V_*-z^4/4$, with $V_*$ for the corresponding parameter values.
\end{proof}

\section[Loss of orbit optimality as the exponent increases]{{Loss of optimality of $\Gamma_0$ as the exponent increases}}
\label{sec:powers}

We compare two specific orbits. Increasing the exponent gives greater weight to large values of $z$. Thus an orbit with a smaller average of $z^4$ can have a larger average for high $k$. We find the first integer exponent $k\ge4$ at which $\qone$ outperforms $\qzero$. {We then extend the comparison to real exponents and locate the crossing of the averages in $[17,18]$.} {Let $\Gamma_1$ denote the orbit $AABB$ in the notation of \cite{Viswanath2003}, with period $T_1\approx3.08$.}
\begin{theorem}
\label{thm:powers}
At $\theta=\theta_0$, there exists a symmetric periodic orbit $\qone$ defined by shooting equation \eqref{eq:shooting} in a neighborhood given approximately by
\[
{(a_1,b_1,\tau_1)\approx(-12.92,\;-17.67,\;1.54).}
\]
{The numbers $a_1$ and $b_1$ are the first two coordinates of the initial point of the second orbit on the section $z=27$, and $\tau_1$ is the travel time to the symmetric point.} {For every real $p\ge18$,
\begin{equation}
\av{z^p}_{\qone}>\av{z^p}_{\qzero}.
\label{eq:competition}
\end{equation}
}
For $k=17$ the two orbit averages are ordered in the opposite way. {On $[17,18]$ there is a unique exponent $p_*$ at which the averages of $z^{p_*}$ on the two orbits coincide, and $p_*\in(17.125,17.375)$. Inequality \eqref{eq:competition} holds for every real $p>p_*$.}
\end{theorem}

\begin{proof}
We find the second orbit $\qone$ on the same section. The initial approximation to the root of the shooting equation is specified by rational numbers in decimal notation. After two refinements, we construct a cube of radius $r_1=2^{-100}$ and compute the preconditioning matrix $M_1$.

The interval integration uses 2048 steps and Taylor series of order $N_1=100$. The Cauchy estimate gives the same remainder bound $10^7 2^{-2N_1}$. Both bounds in \eqref{eq:contraction} hold for the chosen $M_1$ and $r_1$, so the shooting equation \eqref{eq:shooting} has a root in the constructed cube. The interval for $\tau_1$ is positive, and the initial conditions give a nonconstant trajectory. By symmetry, $2\tau_1$ is a period.

We compare the averages of $(z/40)^k$ directly, which reduces the spread of values in the integer arithmetic. Each orbit uses its own uniform phase grid. Models on centered cells are integrated over intervals whose length equals the grid spacing. The intervals cover one half-period after half of the end cell is shifted by symmetry. Verification of the strict sign of the difference after cross-multiplication by the positive durations gives
\begin{equation}
\av{z^k}_{\qone}-\av{z^k}_{\qzero}
\begin{cases}
<0, & 4\le k\le17,\\
>0, & 18\le k\le300
\end{cases}
\qquad (k\in\mathbb Z).
\label{eq:finite-powers}
\end{equation}
A separate interval phase check shows that $z<39.83$ on $\qzero$ and that $z>40.82$ on $\qone$ for at least the fraction $24/2048$ of its period. Hence the average on $\qone$ is at least $(24/2048)40.82^k$, using only the part of the period where $z>40.82$. The average on $\qzero$ is at most $39.83^k$. Therefore
\begin{equation}
\frac{\av{z^k}_{\qone}}{\av{z^k}_{\qzero}}
\ \ge\ \frac{24}{2048}\left(\frac{4082}{3983}\right)^k .
\label{eq:ratio}
\end{equation}
Nonnegativity of $z$ on both orbits follows from \eqref{eq:zpositive}.

For real exponents, define the normalized moments $m_0(p)=\av{(z/40)^p}_{\qzero}$ and $m_1(p)=\av{(z/40)^p}_{\qone}$. For integer $k$, write $u_k=m_0(k)$ and $v_k=m_1(k)$. Positivity of $z$ on both nonconstant periodic orbits follows from \eqref{eq:zpositive} and is also verified on the phase cells. Hölder's inequality implies that the functions $\log m_j(p)$, $j=0,1$, are convex. Hence the secant bounds give, for $0\le \vartheta\le1$,
\[
m_0(k+\vartheta)\le u_k^{1-\vartheta}u_{k+1}^{\vartheta},\qquad
m_1(k+\vartheta)\ge v_k^{1+\vartheta}v_{k-1}^{-\vartheta}.
\]
The same interval models for the moments give the strict bounds
\[
v_k>u_k,\quad v_k^2>v_{k-1}u_{k+1}
\quad (k=18,\ldots,28),\qquad
v_{29}>u_{29},\quad \frac{v_{29}}{v_{28}}>\frac{3983}{4000}.
\]
Products are checked using lower interval endpoints for the left-hand sides and upper endpoints for the right-hand sides. The comparisons use exact rational arithmetic. Dividing the secant bounds gives
\[
\frac{m_1(k+\vartheta)}{m_0(k+\vartheta)}
\ge\left(\frac{v_k}{u_k}\right)^{1-\vartheta}
\left(\frac{v_k^2}{v_{k-1}u_{k+1}}\right)^\vartheta>1
\]
for $18\le k\le28$. Thus inequality \eqref{eq:competition} holds on $[18,29]$. For $p\ge29$, convexity of $\log m_1$ and the bound $z<39.83$ on $\qzero$ give
\[
m_1(p)\ge v_{29}\left(\frac{v_{29}}{v_{28}}\right)^{p-29}
>u_{29}\left(\frac{3983}{4000}\right)^{p-29}\ge m_0(p).
\]
This proves inequality \eqref{eq:competition} for all real $p\ge18$.

To locate the crossing, we additionally verified the interval inequalities
\[
v_{17}u_{18}>v_{16}u_{19},\qquad
v_{17}^{7}v_{18}u_{16}<u_{17}^{9},\qquad
v_{17}^{11}>v_{16}^{3}u_{17}^{5}u_{18}^{3}.
\]
By convexity of the logarithms of the moments, for $17\le p\le18$ we have
\[
\frac{\dd}{\dd p}\log\frac{m_1(p)}{m_0(p)}
\ge\log\frac{v_{17}u_{18}}{v_{16}u_{19}}>0.
\]
Analogous secant bounds for both functions and the last two strict inequalities give
\[
\begin{aligned}
\frac{m_1(17+1/8)}{m_0(17+1/8)}
&\le\left(\frac{v_{17}^{7}v_{18}u_{16}}{u_{17}^{9}}\right)^{1/8}<1,\\
\frac{m_1(17+3/8)}{m_0(17+3/8)}
&\ge\left(\frac{v_{17}^{11}}{v_{16}^{3}u_{17}^{5}u_{18}^{3}}\right)^{1/8}>1.
\end{aligned}
\]
This proves existence and uniqueness of $p_*$ on $[17,18]$, its stated interval enclosure, and $m_1(p)>m_0(p)$ for $p>p_*$. All additional bounds are verified by \texttt{real\_compare.cpp} using the same interval grids for the orbits~\cite{FurtatLorenzCode2026}.
\end{proof}

\begin{figure}[htbp]
\centering
\includegraphics[width=0.95\linewidth]{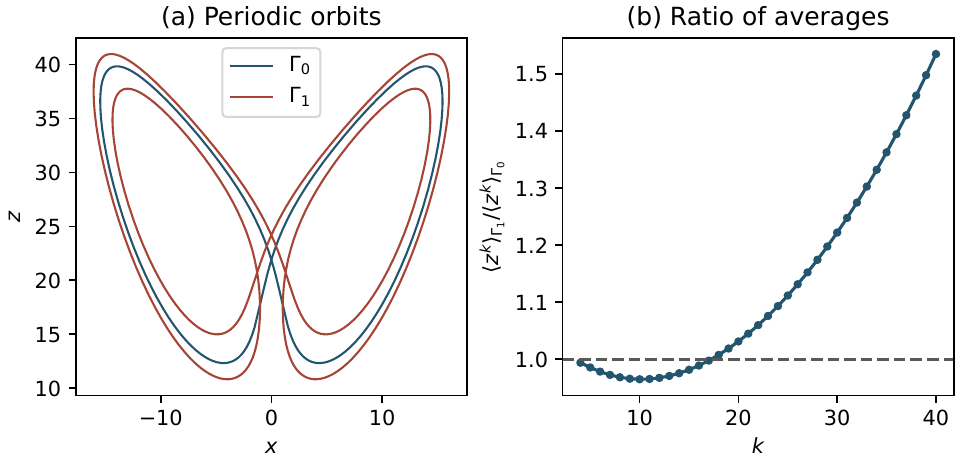}
\caption{(a) Numerically computed projections of the orbits $\Gamma_0$ and $\Gamma_1$ onto the $(x,z)$ plane. (b) Numerical ratio of the averages $\av{z^k}_{\Gamma_1}/\av{z^k}_{\Gamma_0}$ for integer $4\le k\le40$. The dashed line marks equality of the averages. The strict signs of their difference follow from \eqref{eq:finite-powers} and \eqref{eq:ratio}.}
\label{fig:orbits}
\end{figure}

Figure~\ref{fig:orbits} compares the orbits $\Gamma_0$ and $\Gamma_1$. The order of their averages of $z^k$ reverses from $k=17$ to $k=18$. {The exponent $p_*$ characterizes the comparison of these two orbits alone. It does not identify the exact boundary of global optimality of $AB$, since another orbit may outperform $AB$ at a smaller $p$.}

\subsection{Comparison with moments of low order}

The average of a total derivative is zero. The equations for $x^2$ and $z$ therefore give $\int x^2\,\dd\mu=\int xy\,\dd\mu
=\beta\int z\,\dd\mu$. Taking the average of the derivative of $y^2+z^2$ gives
$\int y^2\,\dd\mu=\beta\int (\rho z-z^2)\,\dd\mu$.
Substituting these expressions into the average of $(x-y)^2$ gives
\[
(\rho-1)\int z\,\dd\mu-\int z^2\,\dd\mu
=\frac{1}{\beta}\int(x-y)^2\,\dd\mu .
\]
At the classical parameters, $z\ge0$ on the attractor, so for $\bar z_\mu=\int z\,\dd\mu$ we have $\bar z_\mu\ge0$. The right-hand side of the identity is nonnegative, and Jensen's inequality gives $\bar z_\mu^2\le\int z^2\,\dd\mu$. Hence $\bar z_\mu^2\le(\rho-1)\bar z_\mu$, which for $\rho>1$ yields $\bar z_\mu\le\rho-1$ and $\int z^2\,\dd\mu\le(\rho-1)^2$. These bounds are attained at the nonzero equilibria, where $z=\rho-1$. The exact maximum of the third moment at the classical parameters is known to be $27^3$~\cite{Goluskin2018}. The interval estimates on $\qzero$ give $\av z_{\qzero}\in[23,24]$, $\av{z^2}_{\qzero}\in[613,614]$, and $\av{z^3}_{\qzero}\in[18333,18334]$. Thus the original orbit gives a smaller average than the equilibria for $k=1,2,3$. For $k=5$, the computation gives $\av{z^5}_{\qzero}\in[20192600,20192601]$. This interval encloses the average on the orbit.

\subsection[Real exponents and the optimality threshold]{{Real exponents and the optimality threshold}}

{For real $p>0$, we consider $z^p$ on the attractor and extend the observable off the attractor as $|z|^p$. For $0<p\le3$, the exact upper bound is $27^p$. Indeed, by nonnegativity of $z$ on the attractor and Jensen's inequality,
$\int z^p\,\dd\mu\le(\int z^3\,\dd\mu)^{p/3}\le27^p$.
Equality is attained at the nonzero equilibria. For $0<p<3$, the strict form of Jensen's inequality rules out nonconstant $z$ on the support of a maximizing measure. Then $z=27$ on the support, and invariance together with the equations for $z$ and $x^2$ leaves only the two nonzero equilibria. Thus all maximizing measures for $0<p<3$ are convex mixtures of their point masses.}

{The function $\Psi(p)=\log\av{(z/27)^p}_{\qzero}$ is strictly convex. Indeed, $z$ is strictly positive by \eqref{eq:zpositive}. If $z$ were constant, then $xy=\beta z$, and the equation $(x^2)'=2\sigma(\beta z-x^2)$ together with periodicity would imply an equilibrium. Therefore $\Psi''(p)$ is the positive variance of $\log(z/27)$ under the time measure weighted by $(z/27)^p$ and normalized to a probability measure. We have $\Psi(0)=0$, $\Psi(3)<0$ by the third-moment bound, and $\Psi(4)>0$ by \eqref{eq:value}. Hence there is a unique positive root $p_{\rm eq}\in(3,4)$. The average on $AB$ is smaller than the average at the nonzero equilibria for $0<p<p_{\rm eq}$ and larger for $p>p_{\rm eq}$.}

{There is an open interval around $p=4$ on which $AB$ is the unique global maximizer. Indeed, $h_p(X)=|z|^p$ converges to $z^4$ in $C^3$ on a fixed compact set as $p\to4$, and $h_p=z^p$ on the attractor. The claim follows from Proposition~\ref{prop:pert}.}

{\textit{Conjecture.} Among the integers $k\ge4$, the orbit $AB$ is optimal exactly for $4\le k\le17$. To establish the conjecture, it suffices to prove global optimality for $k=5,\ldots,17$. A preliminary numerical comparison of 21 orbits of up to seven symbols and the family $A^nB$ up to $n=15$ found none that outperformed $AB$ for $4\le k\le17$. At $k=17$ the ratio of the averages on $AABABAB$ and $AB$ was approximately $0.99903$, whereas at $k=18$ the orbit $A^6B$ numerically outperformed $AABB$. The computations in \cite{Goluskin2018}, \S\,3.3, also indicated that $AB$ was optimal among the tested trajectories for symmetric moments of total degrees 5--9.}

{The numerical crossings near $3.4379$ with the equilibria and near $17.040$ with the orbit $A^8B$ provide reference points. The former approximates $p_{\rm eq}$, while the latter suggests a possible right endpoint of the interval. {Theorem~\ref{thm:powers} gives a rigorous upper bound on the right endpoint: the orbit $AB$ loses global optimality for every $p>p_*$, where $p_*<17.375$.} The endpoints of the full global optimality interval in the real exponent $p$ remain open.}

{Let $z_{\rm supp}=\sup_{\mu\in\M_{\theta_0}}\sup_{\supp\mu}z$. Then $\lambda_{\theta_0}(z^p)^{1/p}\to z_{\rm supp}$ as $p\to\infty$. The upper bound follows from $z\le z_{\rm supp}$ on the supports of the measures. For every $0<z_{\rm lev}<z_{\rm supp}$ there exists a measure with $\mu\{z>z_{\rm lev}\}>0$, so
$\lambda_{\theta_0}(z^p)\ge z_{\rm lev}^p\mu\{z>z_{\rm lev}\}$.
In particular, every fixed periodic orbit with $\max z<z_{\rm supp}$ loses optimality at sufficiently high exponents. Establishing infinitely many changes of periodic maximizers also requires proving their existence for an unbounded sequence of exponents.}

\section{A sufficient condition for periodic-orbit optimality}
\label{sec:criterion}

We isolate the general principle. Near the orbit, the residual is required to vanish on the orbit and to decrease quadratically away from it. Farther away, a separate auxiliary function supplies a strict margin. Gluing these functions requires bounding the extra term from the derivative of the cutoff.
\begin{proposition}
\label{prop:general}
Let $f$ and $h$ be smooth, and let $\Gamma$ be a hyperbolic periodic orbit of a smooth flow in $\R^n$. With $\lambda=\av h_\Gamma$, there exists a smooth function $V_{\rm loc}$ in a tube around $\Gamma$ such that
\[
h+L_fV_{\rm loc}-\lambda\le-c_{\rm loc}\,\dist(X,\Gamma)^2
\]
for some $c_{\rm loc}>0$, with the residual equal to zero on $\Gamma$. {Let $K_{\rm gen}$ contain $\Gamma$ and the supports of all invariant probability measures. Let $V_{\rm out}$ be smooth in a neighborhood of $K_{\rm gen}$, and let $\eta$ be a smooth cutoff taking values in $[0,1]$, equal to one near $\Gamma$ and supported inside the tube. For global optimality and uniqueness, it suffices that $R_{\rm out}<0$ on $K_{\rm gen}\cap\{\eta=0\}$ and that the following inequality holds on $K_{\rm gen}\cap\{0<\eta<1\}$:}
\begin{equation}
\eta R_{\rm loc}+(1-\eta)R_{\rm out}
+(V_{\rm loc}-V_{\rm out})L_f\eta<0,\qquad
R_j=h+L_fV_j-\lambda .
\label{eq:glue}
\end{equation}
\end{proposition}
{The subscripts $\mathrm{loc}$ and $\mathrm{out}$ refer to the local and exterior auxiliary functions, respectively. The cutoff $\eta$ takes values between zero and one, equals one near the orbit, and vanishes on the exterior part of the gluing region.}

\begin{proof}
Let $q(t)$ parameterize $\Gamma$ with period $T_\Gamma$. Set $F=\dot q$ and $A=Df(q)$. First solve the adjoint equation
\[
p_{\rm adj}'=-A^\top p_{\rm adj}-\nabla h(q),\qquad p_{\rm adj}(T_\Gamma)=p_{\rm adj}(0).
\] The variational operator over one period has a simple unit multiplier in the direction $F$. The integral compatibility condition for the adjoint problem in this direction is $\int_0^{T_\Gamma}\nabla h(q)\cdot F\,\dd t=0$. A single free constant is fixed by $p_{\rm adj}\cdot F=\lambda-h(q)$. The function $\int_0^t(\lambda-h(q(s)))\,\dd s+p_{\rm adj}(t)\cdot d$ then matches the value and gradient on the orbit. Its residual is of order $O(|d|^2)$ by the same differentiation as in \eqref{eq:E}.

{In the local representation $X=q(t)+d$, the vector $d$ lies in the plane normal to the orbit at $q(t)$. The notation $O(|d|^j)$ denotes a remainder bounded in absolute value by a constant times $|d|^j$ as $d\to0$.} Hyperbolicity splits the transverse linear perturbations into components that decay forward and backward in time. Denote their initial components by $d_s$ and $d_u$ and the linear transport by $\Phi(t+s,t)$. The periodic quadratic form is presented as
\[
Q_t(d)=\int_0^\infty|\Phi(t+s,t)d_s|^2\,\dd s
       -\int_{-\infty}^{0}|\Phi(t+s,t)d_u|^2\,\dd s
\]
{The operator $\Phi(t+s,t)$ transports normal perturbations from phase $t$ to phase $t+s$. The derivative of $Q_t$ along the normal variational dynamics is $-|d_s|^2-|d_u|^2$}: shifting the initial phase changes only the moving limits of integration, and both contributions are negative. The integrals converge by exponential decay in their respective time directions. Smooth dependence on the phase follows from the periodic transport of the bundles by the variational flow and the equation for the derivative of the form. Extension to the nonlinear tube introduces a remainder of order $O(|d|^3)$. Adding a sufficiently large multiple of $Q_t$ yields strict quadratic decrease after reducing the tube radius. The product rule gives \eqref{eq:glue} for $\eta V_{\rm loc}+(1-\eta)V_{\rm out}$. The last term in \eqref{eq:glue} accounts for the change of the cutoff $\eta$ along the trajectory. {Where $\eta=1$, the local estimate applies, and where $\eta=0$, the condition on $R_{\rm out}$ applies. On both sets, $L_f\eta=0$, because $0\le\eta\le1$. In the transition region, \eqref{eq:glue} applies. Integrating the residual proves optimality, and strict inequality off $\Gamma$ proves uniqueness of the measure.}
\end{proof}

\noindent For the specific Lorenz orbits, we use the finite boundary-value checks \eqref{eq:shooting} and \eqref{eq:adjointinit} and the estimates \eqref{eq:E}--\eqref{eq:B}. These checks require no separate hyperbolicity assumption. Condition \eqref{eq:glue} gives the additional estimate needed to pass from the local construction to the global result.

\section{Consequences for switching and rare events}
\label{sec:consequences}

\begin{proposition}
Suppose that for $\mu$-almost every initial condition, the frequency of returns without changing lobes converges to $\nu(\mu)$. Assume that each such return is followed by a segment of duration $t_0>0$ throughout which the distance to $AB$ is at least $d_0>0$, and that these segments are pairwise disjoint. Then
\[
\lambda_{\theta_0}(z^4)-\int z^4\,\dd\mu
\ge 2t_0\min\{1,d_0^2\}\nu(\mu).
\]
\end{proposition}
\begin{proof}
On each segment, the time integral of $D_{\qzero}$ is at least $t_0\min\{1,d_0^2\}$. Sum over the complete segments in $[0,T]$, divide by $T$, and pass to the limit. Integration over initial points with respect to $\mu$ and invariance give a lower bound on $\int D_{\qzero}\,\dd\mu$, to which we apply \eqref{eq:gap}.
\end{proof}
The geometric conditions for the chosen symbolic coding require separate verification.

\begin{proposition}
Assume that $AB$ is hyperbolic with one unstable exponent $\Lambda>0$ and that the initial distribution has a density bounded below by a positive constant on a tube around $AB$. Let $P_T(\epsilon_{\rm prob})$ denote the probability that the average of $z^4$ over time $T$ is at least $\lambda-\epsilon_{\rm prob}$, where $\lambda=\lambda_{\theta_0}(z^4)$. Then for every $\epsilon_{\rm prob}>0$,
\[
\limsup_{T\to\infty}\bigl[-T^{-1}\log P_T(\epsilon_{\rm prob})\bigr]\le\Lambda .
\]
\end{proposition}
\begin{proof}
Straighten the stable and unstable manifolds of the orbit in local coordinates. After Floquet normalization, the transverse equations are $\dot u_+=(\Lambda+O(\delta_{\rm tube}))u_+$ and $\dot u_-=(-\Lambda_s+O(\delta_{\rm tube}))u_-$ for $|u_+|,|u_-|\le\delta_{\rm tube}$, where $\Lambda_s>0$. The factors $u_+$ and $u_-$ follow from the invariance of the corresponding coordinate planes. Trajectories starting in the region given by $|u_-|\le\delta_{\rm tube}$ and $|u_+|\le\delta_{\rm tube}\exp[-(\Lambda+C_{\rm tube}\delta_{\rm tube})T]$ thus remain in the tube up to time $T$ for a suitable $C_{\rm tube}$. The volume of this initial region is at least $c_{\delta_{\rm tube}}\exp[-(\Lambda+C_{\rm tube}\delta_{\rm tube})T]$.

The residual in \eqref{eq:witness} and its first normal derivatives vanish on the orbit. Hence the average along these trajectories is bounded below by
$\lambda-O(\delta_{\rm tube}^2)-2\sup_{X\in\overline{\mathcal T}_{\delta_{\rm tube}}}|V_*(X)|/T$,
where $\overline{\mathcal T}_{\delta_{\rm tube}}$ is the closed coordinate tube in which the trajectories remain. For fixed $\epsilon_{\rm prob}$, we can take $\delta_{\rm tube}$ arbitrarily small and then take $T$ sufficiently large. The lower bound on the density gives the desired inequality.
\end{proof}

\section{Conclusion}
\label{sec:conclusion}

We constructed a smooth density for which the weighted-divergence bound equals the maximal average of $z^4$ in the classical Lorenz system. The deficit for any invariant measure is at least twice the integral of the truncated squared distance to $AB$. This gives quantitative localization of nearly maximizing measures and uniqueness of the maximizing measure on the periodic orbit. The boundary-value correction, the normal representation, and the estimates in the transition layer distinguish the analytic construction from the finite sign checks.

{Persistence of optimality is proved on an explicit parameter cube. Extending the guaranteed range, for example to $\rho\in[27,29]$ with $\sigma,\beta$ fixed, remains a goal for further verification. For real exponents, we obtained the exact bound for $0<p\le3$, a local interval of optimality of $AB$ around $p=4$, and loss of optimality {for all real $p\ge18$. More precisely, $AB$ is outperformed by $AABB$ for $p>p_*$, and $p_*\in(17.125,17.375)$ is the unique crossing of the two averages on $[17,18]$.} The exact integer threshold and the form of the maximizing measures at high exponents remain open.}

{Increasing the coefficient in \eqref{eq:gap} to $c_{\rm gap}>0$ is equivalent to global optimality of $AB$ for the observable $z^4+c_{\rm gap}D_{\qzero}$. Indeed, $\int D_{\qzero}\,\dd\mu_{\qzero}=0$, and comparing the average on the orbit with that of any other measure and rearranging yields the deficit bound. In particular, $c_{\rm gap}=100$ provides a separate verifiable target.}

\section{Reproducibility of the computations}
\label{sec:reproducibility}

The supplied certificate can be verified in Ubuntu or WSL by running \texttt{bash ./verify\_certificate.sh}. The program (\cite{FurtatLorenzCode2026}:https://github.com/Furtat/lorenz-rigorous-computations/releases/tag/v1.0.0) reconstructs the interval grids and checks the certificate bounds. Successful verification ends with the line \texttt{CERTIFICATE\_VERIFIED gap=2}.

{The inequalities for real exponents are checked by \texttt{real\_compare.cpp} on the previously constructed interval grids of the orbits. Successful verification ends with the line
\texttt{REAL\_MOMENTS\_VERIFIED}.\par}

Search and rigorous verification of a new certificate can be launched with \texttt{bash ./run\_verify.sh} in Ubuntu or WSL, or with \texttt{lorenz\_run\_from\_scratch} in MATLAB R2021b on Windows with WSL configured. A successful run ends with the line \texttt{FULL\_VERIFIED}. Instructions and a description of the output files are given in \texttt{README.md}~\cite{FurtatLorenzCode2026}.

\end{document}